\documentclass[11pt,a4paper]{amsart}
\usepackage{amssymb}
\usepackage{enumitem}
\usepackage[hidelinks]{hyperref}

\theoremstyle{plain}
\newtheorem{theorem}{Theorem}[section]
\newtheorem{fact}[theorem]{Fact}
\newtheorem{proposition}[theorem]{Proposition}
\newtheorem{lemma}[theorem]{Lemma}
\newtheorem{corollary}[theorem]{Corollary}
\theoremstyle{definition}
\newtheorem{definition}[theorem]{Definition}
\newtheorem{remark}[theorem]{Remark}
\newtheorem{example}[theorem]{Example}
\numberwithin{equation}{section}

\DeclareMathOperator{\Aut}{Aut}
\newcommand{\BrAut}{\Aut_{\mathrm{Br}}}
\newcommand{\BrHom}{\operatorname{Hom}_{\mathrm{Br}}}
\DeclareMathOperator{\Ann}{Ann}
\DeclareMathOperator{\id}{id}
\DeclareMathOperator{\diag}{diag}
\newcommand{\Fp}{\mathbb{F}_p}

\title{Skew braces with trivial automorphism group}
\author[Yuto Nogata]{Yuto Nogata\\
  \NoCaseChange{3, Bunkyo-cho, Hirosaki-shi, Aomori, 036-8561, JAPAN}}
\thanks{Graduate School of Science and Technology, Hirosaki University.}
\thanks{Email: \href{mailto:h26ds201@hirosaki-u.ac.jp}{\nolinkurl{h26ds201@hirosaki-u.ac.jp}}.}
\date{}
\subjclass[2020]{Primary 08A35; Secondary 20F28}
\keywords{skew brace, automorphism group}

\hypersetup{pdftitle={Skew braces with trivial automorphism group},
  pdfauthor={Yuto Nogata, Hirosaki University}}

\begin{document}
\begin{abstract}
Let $G$ be a group and $\Aut(G)$ be its automorphism group.
Then $\Aut(G)=\{\id\}$ if and only if $|G|\in\{1,2\}$.
For a skew brace $A=(A,\cdot,\circ)$, we define its automorphism group by
$\BrAut(A):=\Aut(A,\cdot)\cap\Aut(A,\circ)$.
For skew braces, $\BrAut(A)=\{\id\}$ does not imply $|A|\in\{1,2\}$.
In this paper, we construct a skew brace $A_{p,q}$ of order $qp^3$
with trivial automorphism group for every odd prime $p$ and every
divisor $q>1$ of $p-1$.
For skew braces $A_1,\ldots,A_m$, we also give necessary and sufficient
conditions for $\BrAut\bigl(\prod_{\mu=1}^m A_\mu\bigr)=\{\id\}$.
Applying this criterion, we show that
$\BrAut\bigl(\prod_{\mu=1}^n A_{p_\mu,q_\mu}\bigr)=\{\id\}$ if and only if
the pairs $(p_\mu,q_\mu)$ are pairwise distinct.
\end{abstract}
\maketitle

\section{Introduction}\label{sec:introduction}

We first recall the definitions of a skew brace and its automorphism group.

\begin{definition}\label{def:skew-brace}
A \emph{skew brace} $A=(A,\cdot,\circ)$ is a set equipped with two
group operations $\cdot$ and $\circ$ such that the brace relation
\[
 a\circ(b\cdot c)=(a\circ b)\cdot a^{-1}\cdot(a\circ c)
 \qquad(a,b,c\in A),
\]
holds. For $a\in A$, we write $a^{-1}$ and $\overline{a}$ for its
inverses in the \emph{additive group} $(A,\cdot)$ and the
\emph{multiplicative group} $(A,\circ)$, respectively.
We write $1_A$ for the common identity of the two groups.
\end{definition}

\begin{definition}
For a skew brace $A=(A,\cdot,\circ)$, we define its \emph{automorphism group}
by $\BrAut(A):=\Aut(A,\cdot)\cap\Aut(A,\circ)$.
\end{definition}

To distinguish the identity map from the group identity $1_A$, we write
$\id$ for the map, or $\id_A$ to specify its domain.

For any group $G$, $\Aut(G)=\{\id\}$ if and only if $|G|\in\{1,2\}$.
In contrast, for every odd prime $p$, there exists a skew brace $A$ of
order $2p^3$ with $\BrAut(A)=\{\id\}$
\cite[Theorem~1.2]{Tsang}. A complete classification of skew braces with trivial automorphism
group remains open.

In this paper, we construct a skew brace $A_{p,q}$ of order $qp^3$
with
\[
 \BrAut(A_{p,q})=\{\id\}
\]
for every odd prime $p$ and every divisor $q>1$ of $p-1$.
The case \(q=2\) recovers a special case of the construction in~\cite[\S6]{Tsang}.

We next define the direct product of skew braces.

\begin{definition}
The \emph{direct product} of skew braces $(A_\mu,\cdot_\mu,\circ_\mu)$,
for $1\leq \mu\leq m$, is the triple
$\bigl(\prod_{\mu=1}^m A_\mu,\cdot,\circ\bigr)$ with operations given by
\begin{equation}\label{eq:direct-product-operations}
 (a_\mu)_{\mu=1}^m\diamond(b_\mu)_{\mu=1}^m
 =(a_\mu\diamond_\mu b_\mu)_{\mu=1}^m
 \qquad(\diamond\in\{\cdot,\circ\}),
\end{equation}
where $a_\mu,b_\mu\in A_\mu$ for each $\mu$.
\end{definition}

Since the brace relation holds coordinatewise,
$\bigl(\prod_{\mu=1}^m A_\mu,\cdot,\circ\bigr)$ is a skew brace
(see~\cite[Example~2.7]{SmoktunowiczVendramin}).

We also give necessary and sufficient conditions for
$\BrAut\bigl(\prod_{\mu=1}^m A_\mu\bigr)=\{\id\}$.
Applying this criterion, we show that
$\BrAut\bigl(\prod_{\mu=1}^n A_{p_\mu,q_\mu}\bigr)=\{\id\}$ if and only if
the pairs $(p_\mu,q_\mu)$ are pairwise distinct.

We now introduce the terminology and notation needed to state our main theorem.
For skew braces $A$ and $B$, we write $\BrHom(A,B)$
for the set of all \emph{skew brace homomorphisms} $A\to B$, that is,
maps that preserve both operations.

For each $x\in A$, define
\begin{equation}\label{eq:lambda-definition}
 \lambda_x^A\colon(A,\cdot)\longrightarrow(A,\cdot),\qquad
 y\longmapsto x^{-1}\cdot(x\circ y).
\end{equation}
Each $\lambda_x^A$ is an automorphism of $(A,\cdot)$, and the map
$\lambda^A\colon(A,\circ)\to\Aut(A,\cdot),\allowbreak\ \mbox{$x\mapsto\lambda_x^A$}$,
is a group homomorphism \cite[Corollary~1.10]{GuarnieriVendramin}.

We call $I\subseteq A$ an \emph{ideal} of $A$ if
$(I,\cdot)\trianglelefteq(A,\cdot)$, $(I,\circ)\trianglelefteq(A,\circ)$, and
$\lambda_x^A(I)=I$ for every $x\in A$.
For an ideal $I$ of $A$, we can define the quotient skew brace $A/I$
(see~\cite{GuarnieriVendramin}). A skew brace $A$ is \emph{abelian} if its two operations coincide and
$(A,\cdot)$ is abelian.

For a skew brace $A=(A,\cdot,\circ)$, define the subbrace $\Ann(A)$
as follows (see~\cite[p.~12]{BallesterBolinches}).
\begin{equation}\label{eq:annihilator}
 \Ann(A):=\{z\in A\mid z\cdot a=a\cdot z=z\circ a=a\circ z
 \quad(\forall a\in A)\}.
\end{equation}
$\Ann(A)$ is an abelian ideal of $A$.

The derived ideal $\partial(A)$ of $A$ is characterized by the following
equivalence for every ideal $M$ of $A$
(see~\cite[Proposition~17]{BallesterBolinches}).
\[
 A/M\text{ is abelian}
 \quad\Longleftrightarrow\quad
 \partial(A)\subseteq M.
\]

Our main theorem consists of three parts,
\eqref{item:main-direct-product-criterion}--\eqref{item:main-product}.

\begin{theorem}[Main theorem]\label{thm:main}
\leavevmode
\begin{enumerate}[
  label=\textup{(T\arabic*)}, ref=T\arabic*
]
 \item\label{item:main-direct-product-criterion}
 For $m\geq1$ and skew braces $A_1,\ldots,A_m$,
 $\BrAut\bigl(\prod_{\mu=1}^m A_\mu\bigr)=\{\id\}$ if and only if
 \textup{(i)}--\textup{(iii)} hold.
 \begin{enumerate}
  \item[\textup{(i)}] $\BrAut(A_\mu)=\{\id\}$ for every $\mu$.
  \item[\textup{(ii)}] For $\mu\ne \nu$, if
    $A_\mu\simeq D\times X_\mu$ and $A_\nu\simeq D\times X_\nu$ for skew braces
    $D,X_\mu,X_\nu$, then $|D|=1$.
  \item[\textup{(iii)}] $\#\BrHom(A_\mu,\Ann(A_\nu))=1$ for every $\mu\ne \nu$.
 \end{enumerate}
  If $A_1,\ldots,A_m$ are finite, then \textup{(iii)} is equivalent to
 \textup{(III)}.
 \begin{itemize}
  \item[\textup{(III)}]
   $\gcd\bigl(|A_\mu/\partial(A_\mu)|,|\Ann(A_\nu)|\bigr)=1$ for all $\mu\ne \nu$.
 \end{itemize}

 \item\label{item:main-construction}
 Let $p$ be an odd prime and $q>1$ be a divisor of $p-1$.
 For each such pair $(p,q)$, fix $r\in\Fp^\times$ of order $q$.
 Put $C=\mathbb{Z}/q\mathbb{Z}$ and $s_i=(r^i-1)/(r-1)$ for $i\in C$.
 The operations in \eqref{eq:A-dot} and \eqref{eq:A-circle} on
 $A=\Fp^3\times C$ define a skew brace
 $A_{p,q}=(A,\cdot,\circ)$ of order $qp^3$ with
 $\BrAut(A_{p,q})=\{\id\}$.
\begin{align}
 (x,i)\cdot(y,j)
 &=\left(\begin{pmatrix}
 x_1+r^iy_1\\ x_2+r^iy_2\\ x_3+y_3+s_i y_2
 \end{pmatrix},i+j\right),\label{eq:A-dot}\\
 (x,i)\circ(y,j)
 &=\left(\begin{pmatrix}
 x_1+r^{2i}y_1+r^ix_3y_2-r^{i-1}s_jx_2\\
 x_2+r^iy_2\\ x_3+r^iy_3
 \end{pmatrix},i+j\right).\label{eq:A-circle}
\end{align}
The groups $(A_{p,q},\cdot)$ and $(A_{p,q},\circ)$ are given in
\eqref{eq:single-additive-group} and \eqref{eq:single-multiplicative-group},
respectively.

 \item\label{item:main-product}
 Let $A=\prod_{\mu=1}^n A_{p_\mu,q_\mu}$, where each $A_{p_\mu,q_\mu}$ is constructed
 as in \eqref{item:main-construction} with $r_\mu\in\mathbb{F}_{p_\mu}^{\times}$ of order $q_\mu$ chosen independently. Then $\BrAut(A)=\{\id\}$ if and only if the pairs $(p_\mu,q_\mu)$ are
 pairwise distinct.
\end{enumerate}
\end{theorem}

\begin{proof}
\eqref{item:main-direct-product-criterion} follows from
Propositions~\ref{prop:direct-product-aut} and~\ref{prop:direct-product-gcd}.
\eqref{item:main-construction} follows from
Theorems~\ref{thm:operations} and~\ref{thm:automorphisms}
and Proposition~\ref{prop:group-structures}.
\eqref{item:main-product} follows from
Corollary~\ref{cor:apq-product-trivial}.\qedhere
\end{proof}

\begin{itemize}
 \item In \S\ref{sec:direct-products}, we give necessary and sufficient
 conditions for a finite direct product of skew braces to have
 trivial automorphism group.

 \item In \S\ref{sec:construction}, we construct a skew brace $A_{p,q}$
 of order $qp^3$ for every odd prime $p$ and every divisor $q>1$ of $p-1$.

 \item In \S\ref{sec:automorphisms}, we prove that
 $\BrAut(A_{p,q})=\{\id\}$ and determine its additive and multiplicative
 groups up to isomorphism.
\item In \S\ref{sec:apq-products}, we apply
\eqref{item:main-direct-product-criterion} to the direct product
$\prod_{\mu=1}^n A_{p_\mu,q_\mu}$ to prove \eqref{item:main-product}.
\end{itemize}

\section{Proof of Theorem~\ref{thm:main}~\texorpdfstring{\eqref{item:main-direct-product-criterion}}{(\ref{item:main-direct-product-criterion})}}\label{sec:direct-products}

Let $A=\prod_{\mu=1}^m A_\mu$ be a direct product of skew braces.
For $a_\mu\in A_\mu$ with $\mu=1,\ldots,m$,
we denote their product in $(A,\cdot)$ by $\prod_{\mu=1}^m a_\mu$.
For maps $f,g$, write $(fg)(x):=f(g(x))$.

For a skew brace $A=(A,\cdot,\circ)$ and $S\subseteq A$, put
\[
 \operatorname{Cb}_A(S)
 :=\{a\in A\mid a\cdot s=s\cdot a=a\circ s=s\circ a
      \quad(\forall s\in S)\}.
\]
By \eqref{eq:annihilator}, $\operatorname{Cb}_A(A)=\Ann(A)$.

\begin{proposition}\label{prop:direct-product-projections}
Let $A$ be a skew brace with two direct product decompositions
$A=\prod_{\mu=1}^{m}A_\mu=\prod_{\kappa=1}^{n}D_\kappa$.
Let $\alpha_\nu,\delta_\kappa\colon A\to A$
be the projections onto $A_\nu$ and $D_\kappa$, respectively. Then the following hold.
\begin{enumerate}[label=\textup{(AD\arabic*)},ref=AD\arabic*]
 \item\label{eq:projection-annihilator}
 For $\mu\ne \nu$ and every $\kappa$, $(\alpha_\nu\delta_\kappa)(A_\mu)\subseteq\Ann(A_\nu)$.

 \item\label{eq:intersection-decompositions}
 If $\#\BrHom(A_\mu,\Ann(A_\nu))=1$ for all $\mu\ne \nu$, then
 $A_\mu=\prod_{\kappa=1}^{n}(A_\mu\cap D_\kappa)$ for every $\mu$ and
 $D_\kappa=\prod_{\mu=1}^{m}(A_\mu\cap D_\kappa)$ for every $\kappa$.
\end{enumerate}
\end{proposition}

\begin{proof}
\eqref{eq:projection-annihilator}.
For $\mu\ne \nu$, we have $A_\mu\subseteq\operatorname{Cb}_A(A_\nu)$. Hence
\[
 \begin{aligned}
 \delta_\kappa(A_\mu)&\subseteq\delta_\kappa\bigl(\operatorname{Cb}_A(A_\nu)\bigr)\\
 &=D_\kappa\cap\operatorname{Cb}_A(A_\nu)\subseteq\operatorname{Cb}_A(A_\nu).
 \end{aligned}
\]
Applying $\alpha_\nu$, we obtain
\[
 (\alpha_\nu\delta_\kappa)(A_\mu)
 \subseteq \alpha_\nu\bigl(\operatorname{Cb}_A(A_\nu)\bigr)
 = \operatorname{Cb}_{A_\nu}(A_\nu)
 = \Ann(A_\nu).
\]

\eqref{eq:intersection-decompositions}.
Fix $\mu,\kappa$ and let $x\in A_\mu$.

For every $\nu\ne \mu$, \eqref{eq:projection-annihilator}
and $\#\BrHom(A_\mu,\Ann(A_\nu))=1$ give
\[
 \alpha_\nu(\delta_\kappa(x))=1_{A_\nu},
\]
so $\delta_\kappa(x)\in A_\mu$, and hence $\delta_\kappa(A_\mu)\subseteq A_\mu\cap D_\kappa$.
The reverse inclusion is immediate since $\delta_\kappa$ fixes $D_\kappa$ pointwise.
Hence $\delta_\kappa(A_\mu)=A_\mu\cap D_\kappa$.

Each $x\in A_\mu$ satisfies $x=\prod_{\kappa=1}^n\delta_\kappa(x)$
with $\delta_\kappa(x)\in A_\mu\cap D_\kappa$ for every $\kappa$. Thus
$A_\mu\subseteq\prod_{\kappa=1}^n(A_\mu\cap D_\kappa)\subseteq A_\mu$, so
$A_\mu=\prod_{\kappa=1}^n(A_\mu\cap D_\kappa)$.
Finally, since $\delta_\kappa$ is a homomorphism,
$D_\kappa=\delta_\kappa(A)=\prod_{\mu=1}^m\delta_\kappa(A_\mu)
=\prod_{\mu=1}^m(A_\mu\cap D_\kappa)$.
\end{proof}

\begin{proposition}\label{prop:direct-product-aut}
Let $A_1,\ldots,A_m$ be skew braces. Then
$\BrAut\bigl(\prod_{\mu=1}^{m}A_\mu\bigr)=\{\id\}
\iff
\text{\textup{(i)}--\textup{(iii)} of
\eqref{item:main-direct-product-criterion} hold}$.
\end{proposition}

\begin{proof}
Put $A=\prod_{\mu=1}^m A_\mu$.

\textup{($\Rightarrow$)} Suppose $\BrAut(A)=\{\id\}$.
Every $f\in\BrAut(A_\mu)$ extends to an automorphism of $A$ by fixing
the other coordinates. Hence $f=\id_{A_\mu}$, proving \textup{(i)}.

Let $\mu\ne \nu$. Suppose that, up to isomorphism,
$A_\mu=D\times X_\mu$ and $A_\nu=D\times X_\nu$. Write $\mathbf{a}=(a_\kappa)_{\kappa\notin\{\mu,\nu\}}$ and define
\[
 S\colon A\longrightarrow A,\qquad
 \bigl((d_\mu,x_\mu),(d_\nu,x_\nu),\mathbf{a}\bigr)
 \longmapsto
 \bigl((d_\nu,x_\mu),(d_\mu,x_\nu),\mathbf{a}\bigr).
\]
Since $S\in\BrAut(A)=\{\id\}$, we have $|D|=1$, proving \textup{(ii)}.

For $\mu\ne \nu$, let $g\in\BrHom(A_\mu,\Ann(A_\nu))$. Define
\[
 F_g\colon A\longrightarrow A,\qquad
 (a_\mu,a_\nu,\mathbf a)\longmapsto
 (a_\mu,g(a_\mu)\cdot_\nu a_\nu,\mathbf a).
\]
By \eqref{eq:annihilator}, for $x\in A_\mu$ and $y\in A_\nu$ we have
$g(x)\cdot_\nu y=y\cdot_\nu g(x)=g(x)\circ_\nu y=y\circ_\nu g(x)$.
Since $g$ is a skew brace homomorphism, for $a,b\in A$ and
$\diamond\in\{\cdot,\circ\}$ we obtain
\[
 g(a_\mu\diamond_\mu b_\mu)\diamond_\nu(a_\nu\diamond_\nu b_\nu)
 =(g(a_\mu)\diamond_\nu a_\nu)\diamond_\nu(g(b_\mu)\diamond_\nu b_\nu).
\]
Since $F_g$ fixes the other coordinates,
$F_g(a\diamond b)=F_g(a)\diamond F_g(b)$.
Its inverse is given by
$F_g^{-1}(a_\mu,a_\nu,\mathbf a)
=(a_\mu,g(a_\mu)^{-1}\cdot_\nu a_\nu,\mathbf a)$.
Hence $F_g\in\BrAut(A)=\{\id\}$. Taking $a_\nu=1_{A_\nu}$ gives
$g(a_\mu)=1_{A_\nu}$ for every $a_\mu\in A_\mu$.
Thus $g$ is trivial, which proves \textup{(iii)}.

\textup{($\Leftarrow$)} Assume \textup{(i)}--\textup{(iii)} and let
$F\in\BrAut(A)$.
For $a_\mu\in A_\mu$, we have
$F\bigl(\prod_{\mu=1}^m a_\mu\bigr)=\prod_{\mu=1}^m F(a_\mu)$.
Since $F(A)=A$, we obtain the two direct product decompositions
$
 A=\prod_{\mu=1}^m A_\mu=\prod_{\mu=1}^m F(A_\mu).
$
By \textup{(iii)}, applying \eqref{eq:intersection-decompositions}
to these decompositions gives
\[
 A_\mu=\prod_{\kappa=1}^m\bigl(A_\mu\cap F(A_\kappa)\bigr),
 \qquad
 F(A_\nu)=\prod_{\kappa=1}^m\bigl(A_\kappa\cap F(A_\nu)\bigr).
\]
Fix $\mu\ne \nu$ and put $D=A_\mu\cap F(A_\nu)$. Then
\[
 A_\mu\simeq D\times\prod_{\kappa\ne \nu}\bigl(A_\mu\cap F(A_\kappa)\bigr),\qquad
 A_\nu\simeq F(A_\nu)\simeq D\times\prod_{\kappa\ne \mu}\bigl(A_\kappa\cap F(A_\nu)\bigr).
\]
By \textup{(ii)}, $|D|=1$. Thus $A_\mu\cap F(A_\nu)=\{1_A\}$ whenever
$\mu\ne \nu$. For each $\nu$, the two decompositions therefore give
\[
 \begin{aligned}
 A_\nu&=\prod_{\kappa=1}^m\bigl(A_\nu\cap F(A_\kappa)\bigr)
     =A_\nu\cap F(A_\nu),\\
 F(A_\nu)&=\prod_{\kappa=1}^m\bigl(A_\kappa\cap F(A_\nu)\bigr)
       =A_\nu\cap F(A_\nu).
 \end{aligned}
\]
Hence $F(A_\nu)=A_\nu$ for every $\nu$. By \textup{(i)},
$F|_{A_\nu}=\id_{A_\nu}$ for every $\nu$, so $F=\id_A$.
\end{proof}

\begin{fact}[{cf.~\cite[\S5]{GranLetourmyVendramin}}]
\label{fact:abelianization-hom}
Let $A$ be a skew brace, let $B$ be an abelian skew brace, and let
$\pi\colon A\to A/\partial(A)$ be the quotient map. Then the map
\[
 \operatorname{Hom}\bigl((A/\partial(A),\cdot),(B,\cdot)\bigr)
 \longrightarrow \BrHom(A,B),\qquad
 h\longmapsto h\pi
\]
is bijective.
\end{fact}

For a positive integer $m$, write $C_m$ for the cyclic group of order $m$.

\begin{fact}[{\cite[(1.24)]{LubotzkySegal}}]
\label{fact:finite-abelian-hom}
Let $H$ and $K$ be finite abelian groups with
$H\simeq\prod_{\mu=1}^r C_{m_\mu}$ and $K\simeq\prod_{\nu=1}^s C_{n_\nu}$.
Then
\[
 \#\operatorname{Hom}(H,K)
 =\prod_{\mu=1}^r\prod_{\nu=1}^s\gcd(m_\mu,n_\nu).
\]
In particular, $\#\operatorname{Hom}(H,K)=1$ if and only if
$\gcd(|H|,|K|)=1$.
\end{fact}

\begin{proposition}\label{prop:direct-product-gcd}
Let $A_1,\ldots,A_m$ be finite skew braces. Then
$\textup{(iii)}\iff\textup{(III)}$ in
\eqref{item:main-direct-product-criterion}.
\end{proposition}

\begin{proof}
For each $\mu\ne \nu$, put $H=(A_\mu/\partial(A_\mu),\cdot_\mu)$ and
$K=(\Ann(A_\nu),\cdot_\nu)$. Since $\Ann(A_\nu)$ is an abelian skew brace,
Fact~\ref{fact:abelianization-hom} gives
\[
 \#\BrHom(A_\mu,\Ann(A_\nu))=\#\operatorname{Hom}(H,K),
\]
which equals $1$ if and only if $\gcd(|H|,|K|)=1$ by Fact~\ref{fact:finite-abelian-hom}.
\end{proof}

\section{Construction of \texorpdfstring{$A_{p,q}$}{A(p,q)}}\label{sec:construction}
Starting from the construction in~\cite[\S6]{Tsang},
we construct the skew brace $A_{p,q}$. Let $p$ be an odd prime and put $B=\Fp^3$ with standard basis
$e_1,e_2,e_3$. For $x=(x_1,x_2,x_3)^{\mathsf T}$ and
$y=(y_1,y_2,y_3)^{\mathsf T}$ in $B$, define $\circ_B$ by
\begin{equation}\label{eq:B-circle}
 x\circ_B y=
 \begin{pmatrix}
  x_1+y_1+x_3y_2\\
  x_2+y_2\\
  x_3+y_3
 \end{pmatrix}.
\end{equation}
By~\cite[pp.~13--14]{Tsang}, $(B,+,\circ_B)$ is a skew brace.
Write $0_B$ for the common identity. Let $H_p=\operatorname{UT}_3(\Fp)$ be the group of upper
unitriangular $3\times3$ matrices over $\Fp$. Then $(B,+)\simeq C_p^3$, and $(B,\circ_B)\simeq H_p$ via
\begin{equation}\label{eq:B-Heisenberg}
 \iota\colon (B,\circ_B)\longrightarrow H_p,\qquad
 x\longmapsto
 \begin{pmatrix}
  1 & x_3 & x_1\\
  0 & 1   & x_2\\
  0 & 0   & 1
 \end{pmatrix}.
\end{equation}
Let $q>1$ divide $p-1$, and regard $C=\mathbb{Z}/q\mathbb{Z}$ as the
trivial brace $(C,+,+)$.
In what follows, unless otherwise specified, we write
$x,y\in B$ and $i,j\in C$.

\begin{fact}[{\cite[Theorem~4.1]{Tsang}}]\label{fact:construction}
Suppose that $\phi,\gamma\colon C\to\Aut(B,+)$ and
$\psi\colon C\to\Aut(B,\circ_B)$ are group homomorphisms. Write $\phi_i:=\phi(i)$, $\gamma_i:=\gamma(i)$,
and $\psi_i:=\psi(i)$. Assume that, for all $x\in B$ and $i,j\in C$,
\begin{align}
 \gamma_i\lambda^B_{\psi_i^{-1}(x)}&=\lambda_x^B\gamma_i,
 \tag{C1}\label{eq:T1}\\
 \phi_i\lambda_x^B&=\lambda_x^B\phi_i,
 \tag{C2}\label{eq:T2}\\
 \phi_i\gamma_j&=\gamma_j\phi_i,
 \tag{C3}\label{eq:T3}\\
 \phi_j(\gamma_{i+j}\psi_{i+j}^{-1}-\gamma_j\psi_j^{-1})
 &=\gamma_i\psi_i^{-1}-\id_B.
 \tag{C4}\label{eq:T4}
\end{align}
Put $D_i=\phi_i\gamma_i$. Then the operations
\begin{gather}
 (x,i)\cdot(y,j)=(x+\phi_i(y),i+j),\label{eq:transport-dot}\\
 (D_i(x),i)\circ(D_j(y),j)
   =\bigl(D_{i+j}(\psi_j^{-1}(x)\mathbin{\circ_B} y),i+j\bigr)
     \label{eq:transport-circle}
\end{gather}
define a skew brace $(B\times C,\cdot,\circ)$.
\end{fact}

In this section, we construct group homomorphisms
$\phi$, $\gamma$, and $\psi$ satisfying \eqref{eq:T1}--\eqref{eq:T4}
and apply Fact~\ref{fact:construction} to obtain the skew brace
$A_{p,q}=(B\times C,\cdot,\circ)$. We then show that the operations
\eqref{eq:transport-dot} and \eqref{eq:transport-circle} are given
explicitly by \eqref{eq:A-dot} and \eqref{eq:A-circle}, respectively.
In the calculations that follow, we use the same symbol
for a linear map $f\colon B\to B$ and its matrix with respect to the
standard basis.

Since $q\mid p-1$, we may fix $r\in\Fp^\times$ of order $q$. Define linear maps
$\Phi,\Gamma,\Psi\colon B\to B$ by
\begin{equation}\label{eq:generator-matrices}
 \Phi=\begin{pmatrix}r&0&0\\0&r&0\\0&1&1\end{pmatrix},\qquad
 \Gamma=\begin{pmatrix}r&0&0\\0&1&0\\0&-1&r\end{pmatrix},\qquad
 \Psi=\begin{pmatrix}r^2&1&0\\0&r&0\\0&0&r\end{pmatrix}.
\end{equation}
For the computations below, we also write
$s_k=(r^k-1)/(r-1)$ for $k\in\mathbb Z$.
Since $r^q=1$, we have $s_q=0$ and $s_{k+q}=s_k$, so $s_k$ depends
only on $k\bmod q$. Using $s_{k+1}=rs_k+1=s_k+r^k$, we obtain
\begin{gather}
 \Phi^k=\begin{pmatrix}r^k&0&0\\0&r^k&0\\0&s_k&1\end{pmatrix},\qquad
 \Phi^k(x)=\begin{pmatrix}r^kx_1\\r^kx_2\\s_k x_2+x_3\end{pmatrix},
 \label{eq:phi-powers}\\
 \Gamma^k=\begin{pmatrix}r^k&0&0\\0&1&0\\0&-s_k&r^k\end{pmatrix},\qquad
 \Gamma^k(x)=\begin{pmatrix}r^kx_1\\x_2\\-s_k x_2+r^kx_3\end{pmatrix},
 \label{eq:gamma-powers}\\
 \Psi^k=\begin{pmatrix}r^{2k}&r^{k-1}s_k&0\\0&r^k&0\\0&0&r^k\end{pmatrix},\qquad
 \Psi^k(x)=\begin{pmatrix}r^{2k}x_1+r^{k-1}s_k x_2\\r^kx_2\\r^kx_3\end{pmatrix},
 \label{eq:psi-powers}
\end{gather}
and hence $\Phi^q=\Gamma^q=\Psi^q=\id_B$. In particular,
$\Phi,\Gamma\in\Aut(B,+)$. By~\cite[Lemma~6.1]{Tsang}, we have
\begin{equation}\label{eq:AutB}
 \BrAut(B)=\left\{
 \begin{pmatrix}uv&b&t\\0&u&0\\0&0&v\end{pmatrix}
 \mid u,v\in\Fp^\times,\ b,t\in\Fp\right\},
\end{equation}
and hence $\Psi\in\BrAut(B)$.

Since the powers of $\Phi,\Gamma,\Psi$ depend only on the exponent
modulo $q$, we define the group homomorphisms
$\phi,\gamma\colon C\to\Aut(B,+)$ and $\psi\colon C\to\Aut(B,\circ_B)$
by $\phi_i=\Phi^i$, $\gamma_i=\Gamma^i$, and $\psi_i=\Psi^i$.

To verify \eqref{eq:T4}, we use the linear map
\begin{equation}\label{eq:L-definition}
 L\colon B\longrightarrow B,\qquad
 x\longmapsto
 \begin{pmatrix}
  x_1+x_2/(r(r-1))\\
  x_2\\
  x_2/(r-1)
 \end{pmatrix}.
\end{equation}

\begin{lemma}\label{lem:action-identities}
We have
\begin{gather}
 \psi_i^{-1}(x)
 =\begin{pmatrix}
 r^{-2i}(x_1-r^{-1}s_i x_2)\\
 r^{-i}x_2\\
 r^{-i}x_3
 \end{pmatrix},\label{eq:psi-inverse}\\
 (\gamma_i\psi_i^{-1})(x)-x
 =(r^{-i}-1)L(x),\label{eq:action-difference}\\
 \phi_i(L(x))=r^i L(x).\label{eq:L-eigenvector}
\end{gather}
\end{lemma}

\begin{proof}
Write $z=\psi_i^{-1}(x)$. Since $\psi_i(z)=x$, we have $r^{2i}z_1+r^{i-1}s_i z_2=x_1$,
$r^iz_2=x_2$, and $r^iz_3=x_3$. A direct calculation gives
$z_1=r^{-2i}(x_1-r^{-1}s_i x_2)$, which proves \eqref{eq:psi-inverse}.
Then
\[
 \begin{aligned}
 (\gamma_i\psi_i^{-1})(x)
 &\overset{\eqref{eq:gamma-powers},\,\eqref{eq:psi-inverse}}{=}
 \begin{pmatrix}r^i&0&0\\0&1&0\\0&-s_i&r^i\end{pmatrix}
 \begin{pmatrix}
 r^{-2i}(x_1-r^{-1}s_i x_2)\\r^{-i}x_2\\r^{-i}x_3
 \end{pmatrix}\\
 &=\begin{pmatrix}
 r^{-i}x_1-r^{-i-1}s_i x_2\\r^{-i}x_2\\x_3-r^{-i}s_i x_2
 \end{pmatrix}.
 \end{aligned}
\]
Since $-r^{-i}s_i=(r^{-i}-1)/(r-1)$,
\[
 \begin{aligned}
 (\gamma_i\psi_i^{-1})(x)-x
 &=\begin{pmatrix}
 (r^{-i}-1)x_1-r^{-i-1}s_i x_2\\
 (r^{-i}-1)x_2\\-r^{-i}s_i x_2
 \end{pmatrix}\\
 &=(r^{-i}-1)
 \begin{pmatrix}x_1+x_2/(r(r-1))\\x_2\\x_2/(r-1)\end{pmatrix}
 \overset{\eqref{eq:L-definition}}{=}(r^{-i}-1)L(x).
 \end{aligned}
\]
Also,
\[
 \begin{aligned}
 \phi_i(L(x))
 &\overset{\eqref{eq:phi-powers},\,\eqref{eq:L-definition}}{=}
 \begin{pmatrix}r^i&0&0\\0&r^i&0\\0&s_i&1\end{pmatrix}
 \begin{pmatrix}x_1+x_2/(r(r-1))\\x_2\\x_2/(r-1)\end{pmatrix}\\
 &=\begin{pmatrix}
 r^i\bigl(x_1+x_2/(r(r-1))\bigr)\\
 r^i x_2\\s_i x_2+x_2/(r-1)
 \end{pmatrix}\\
 &=\begin{pmatrix}
 r^i\bigl(x_1+x_2/(r(r-1))\bigr)\\r^i x_2\\r^i x_2/(r-1)
 \end{pmatrix}
 \overset{\eqref{eq:L-definition}}{=}r^i L(x).
 \end{aligned}
\]
\end{proof}

\begin{proposition}\label{prop:compatibility}
The homomorphisms $\phi$, $\gamma$, and $\psi$ satisfy
\eqref{eq:T1}--\eqref{eq:T4}.
\end{proposition}

\begin{proof}
By \eqref{eq:B-circle}, we have
\begin{equation}\label{eq:B-lambda}
 \lambda_x^B(y)=-x+(x\circ_B y)
 =\begin{pmatrix}
   y_1+x_3y_2\\
   y_2\\
   y_3
  \end{pmatrix},
 \quad
 \lambda_x^B=
 \begin{pmatrix}
  1&x_3&0\\
  0&1&0\\
  0&0&1
 \end{pmatrix}.
\end{equation}

\emph{Identity \eqref{eq:T1}.}
\[
 (\gamma_i\lambda^B_{\psi_i^{-1}(x)})(y)
 \overset{\eqref{eq:psi-inverse},\,\eqref{eq:B-lambda}}{=}
 \gamma_i\begin{pmatrix}y_1+r^{-i}x_3y_2\\y_2\\y_3\end{pmatrix}
 \overset{\eqref{eq:gamma-powers}}{=}
 \begin{pmatrix}r^iy_1+x_3y_2\\y_2\\-s_i y_2+r^iy_3\end{pmatrix}.
\]
\[
 (\lambda_x^B\gamma_i)(y)
 \overset{\eqref{eq:gamma-powers}}{=}
 \lambda_x^B\begin{pmatrix}r^iy_1\\y_2\\-s_i y_2+r^iy_3\end{pmatrix}
 \overset{\eqref{eq:B-lambda}}{=}
 \begin{pmatrix}r^iy_1+x_3y_2\\y_2\\-s_i y_2+r^iy_3\end{pmatrix}.
\]

\emph{Identity \eqref{eq:T2}.}
\[
 \begin{aligned}
 (\phi_i\lambda_x^B)(y)
 &\overset{\eqref{eq:B-lambda}}{=}
 \phi_i\begin{pmatrix}y_1+x_3y_2\\y_2\\y_3\end{pmatrix}
 \overset{\eqref{eq:phi-powers}}{=}
 \begin{pmatrix}r^iy_1+r^ix_3y_2\\r^iy_2\\s_i y_2+y_3\end{pmatrix},\\
 (\lambda_x^B\phi_i)(y)
 &\overset{\eqref{eq:phi-powers}}{=}
 \lambda_x^B\begin{pmatrix}r^iy_1\\r^iy_2\\s_i y_2+y_3\end{pmatrix}
 \overset{\eqref{eq:B-lambda}}{=}
 \begin{pmatrix}r^iy_1+x_3r^iy_2\\r^iy_2\\s_i y_2+y_3\end{pmatrix}.
 \end{aligned}
\]

\emph{Identity \eqref{eq:T3}.}
\[
 \begin{aligned}
 (\phi_i\gamma_j)(y)
 &\overset{\eqref{eq:gamma-powers}}{=}
 \phi_i\begin{pmatrix}r^jy_1\\y_2\\-s_jy_2+r^jy_3\end{pmatrix}
 \overset{\eqref{eq:phi-powers}}{=}
 \begin{pmatrix}r^{i+j}y_1\\r^iy_2\\(s_i-s_j)y_2+r^jy_3\end{pmatrix},\\
 (\gamma_j\phi_i)(y)
 &\overset{\eqref{eq:phi-powers}}{=}
 \gamma_j\begin{pmatrix}r^iy_1\\r^iy_2\\s_i y_2+y_3\end{pmatrix}
 \overset{\eqref{eq:gamma-powers}}{=}
 \begin{pmatrix}r^{i+j}y_1\\r^iy_2\\(-r^is_j+r^js_i)y_2+r^jy_3\end{pmatrix}.
 \end{aligned}
\]
The third coordinates agree because
\[
 -r^is_j+r^js_i
 =\frac{-r^i(r^j-1)+r^j(r^i-1)}{r-1}
 =\frac{r^i-r^j}{r-1}=s_i-s_j.
\]

\emph{Identity \eqref{eq:T4}.}
\[
 \begin{aligned}
 &\phi_j\bigl((\gamma_{i+j}\psi_{i+j}^{-1})(x)-(\gamma_j\psi_j^{-1})(x)\bigr)\\
 &\quad\overset{\eqref{eq:action-difference}}{=}
   \bigl((r^{-(i+j)}-1)-(r^{-j}-1)\bigr)\phi_j(L(x))\\
 &\quad=r^{-j}(r^{-i}-1)\phi_j(L(x))
   \overset{\eqref{eq:L-eigenvector}}{=}(r^{-i}-1)L(x)
   \overset{\eqref{eq:action-difference}}{=}(\gamma_i\psi_i^{-1})(x)-x.
 \end{aligned}
\]

\end{proof}

Thus, by Fact~\ref{fact:construction}, the operations
\eqref{eq:transport-dot} and~\eqref{eq:transport-circle} define the
skew brace $A_{p,q}=(B\times C,\cdot,\circ)$ of order $qp^3$.

\begin{theorem}\label{thm:operations}
\eqref{eq:transport-dot} and~\eqref{eq:transport-circle}
can be rewritten as \eqref{eq:A-dot} and~\eqref{eq:A-circle}, respectively.
\end{theorem}

\begin{proof}
We have
\[
 (x,i)\cdot(y,j)
 \overset{\eqref{eq:transport-dot}}{=}(x+\phi_i(y),i+j)
 \overset{\eqref{eq:phi-powers}}{=}
 \left(\begin{pmatrix}x_1+r^iy_1\\x_2+r^iy_2\\x_3+s_i y_2+y_3\end{pmatrix},i+j\right),
\]
which is \eqref{eq:A-dot}. Also we have
\begin{equation}\label{eq:transport-arbitrary}
 (x,i)\circ(y,j)
 \overset{\eqref{eq:transport-circle}}{=}
 \bigl(D_{i+j}(\psi_j^{-1}(D_i^{-1}(x))\mathbin{\circ_B} D_j^{-1}(y)),i+j\bigr).
\end{equation}
Since $D_i=\phi_i\gamma_i$, \eqref{eq:phi-powers} and~\eqref{eq:gamma-powers} give
\begin{equation}\label{eq:D}
 D_i=\diag(r^{2i},r^i,r^i),\qquad
 D_i^{-1}=\diag(r^{-2i},r^{-i},r^{-i}).
\end{equation}
By \eqref{eq:psi-inverse} and~\eqref{eq:D},
\[
 D_i^{-1}(x)=
 \begin{pmatrix}
 r^{-2i}x_1\\r^{-i}x_2\\r^{-i}x_3
 \end{pmatrix},
 \quad
 \psi_j^{-1}(D_i^{-1}(x))=
 \begin{pmatrix}
 r^{-2j}(r^{-2i}x_1-r^{-i-1}s_jx_2)\\
 r^{-i-j}x_2\\r^{-i-j}x_3
 \end{pmatrix}.
\]

Hence we have
\[
 \begin{aligned}
 &\psi_j^{-1}(D_i^{-1}(x))\mathbin{\circ_B} D_j^{-1}(y)\\
 &\qquad\overset{\eqref{eq:B-circle}}{=}
 \begin{pmatrix}
 r^{-2j}(r^{-2i}x_1-r^{-i-1}s_jx_2+y_1+r^{-i}x_3y_2)\\
 r^{-j}(r^{-i}x_2+y_2)\\
 r^{-j}(r^{-i}x_3+y_3)
 \end{pmatrix}.
 \end{aligned}
\]
Multiplying by $D_{i+j}$ gives
\[
 D_{i+j}(\psi_j^{-1}(D_i^{-1}(x))\mathbin{\circ_B} D_j^{-1}(y))\mathrel{\overset{\eqref{eq:D}}{=}}
 \begin{pmatrix}
 x_1+r^{2i}y_1+r^ix_3y_2-r^{i-1}s_jx_2\\
 x_2+r^iy_2\\x_3+r^iy_3
 \end{pmatrix}.
\]
Thus \eqref{eq:transport-arbitrary} gives \eqref{eq:A-circle}.
\end{proof}

For any $z\in\Fp^\times$ of order $q$, let
$A_{p,q}(z)=(B\times C,\cdot_z,\circ_z)$ be the skew brace defined by
\eqref{eq:A-dot} and~\eqref{eq:A-circle} with $r=z$.

\begin{proposition}\label{prop:choice-of-root}
For any $r,t\in\Fp^\times$ of order $q$, we have
$A_{p,q}(r)\simeq A_{p,q}(t)$.
\end{proposition}

\begin{proof}
Choose $\ell\in(\mathbb Z/q\mathbb Z)^\times$ such that $t^\ell=r$.
Put $\eta=r/t$ and $\zeta=\eta(r-1)/(t-1)$. Then $\eta,\zeta\in\Fp^\times$, and
\begin{equation}\label{eq:root-isomorphism}
 F\colon A_{p,q}(r)\longrightarrow A_{p,q}(t),\qquad
 (x,i)\longmapsto\bigl(\diag(\eta\zeta,\eta,\zeta)x,\ell i\bigr)
\end{equation}
is bijective. Write $s_i(z)=(z^i-1)/(z-1)$ for $z\in\{r,t\}$.
Since $t^{\ell i}=r^i$ for every $i$, we obtain the following
identities for all $i,j\in C$.
\begin{align}
 \eta s_{\ell i}(t)
 &=\eta\frac{r^{i}-1}{t-1}
 =\zeta s_{i}(r),\label{eq:root-sums}\\
 \eta t^{\ell i-1}s_{\ell j}(t)
 &=\frac{r^i}{t}\,\zeta s_j(r)
 =\eta\zeta r^{i-1}s_j(r).\label{eq:root-mixed}
\end{align}

For the additive operation, \eqref{eq:A-dot} and \eqref{eq:root-isomorphism} give
\begin{gather*}
 F\bigl((x,i)\cdot_r(y,j)\bigr) =
 \left(
 \begin{pmatrix}
  \eta\zeta(x_1+r^i y_1)\\
  \eta(x_2+r^i y_2)\\
  \zeta(x_3+y_3+s_i(r)y_2)
 \end{pmatrix},\,\ell(i+j)
 \right),\\
 F((x,i))\cdot_t F((y,j)) =
 \left(
 \begin{pmatrix}
  \eta\zeta x_1+t^{\ell i}\eta\zeta y_1\\
  \eta x_2+t^{\ell i}\eta y_2\\
  \zeta x_3+\zeta y_3+s_{\ell i}(t)\eta y_2
 \end{pmatrix},\,\ell i+\ell j
 \right).
\end{gather*}
Since $t^{\ell i}=r^i$ and $\ell(i+j)=\ell i+\ell j$,
the two equations and \eqref{eq:root-sums} show that $F$ preserves
the additive operation.

For the multiplicative operation, \eqref{eq:A-circle} and \eqref{eq:root-isomorphism} give
\begin{gather*}
 \begin{array}{@{}l@{}}\displaystyle F\bigl((x,i)\circ_r(y,j)\bigr)\\[-1pt] \displaystyle\quad{}=
 \left(
 \begin{pmatrix}
  \eta\zeta(x_1+r^{2i}y_1+r^i x_3y_2-r^{i-1}s_j(r)x_2)\\
  \eta(x_2+r^i y_2)\\
  \zeta(x_3+r^i y_3)
 \end{pmatrix},\,\ell(i+j)
 \right),\end{array}\\[2pt]
 \begin{array}{@{}l@{}}\displaystyle F((x,i))\circ_t F((y,j))\\[-1pt] \displaystyle\quad{}=
 \left(
 \begin{pmatrix}
  \eta\zeta\bigl(x_1+t^{2\ell i}y_1+t^{\ell i}x_3y_2\bigr)
   -\eta t^{\ell i-1}s_{\ell j}(t)x_2\\
  \eta x_2+t^{\ell i}\eta y_2\\
  \zeta x_3+t^{\ell i}\zeta y_3
 \end{pmatrix},\,\ell i+\ell j
 \right).\end{array}
\end{gather*}
Since $t^{\ell i}=r^i$ and $\ell(i+j)=\ell i+\ell j$,
the two equations and \eqref{eq:root-mixed} show that $F$ preserves
the multiplicative operation.
Thus $F$ is a skew brace isomorphism.
\end{proof}

\section{Proof of Theorem~\ref{thm:main}~\texorpdfstring{\eqref{item:main-construction}}{(\ref{item:main-construction})}}\label{sec:automorphisms}

As shown in \S\ref{sec:construction}, the operations
\eqref{eq:A-dot} and~\eqref{eq:A-circle} define the skew brace
$(A_{p,q},\cdot,\circ)$. In this section, we prove that
$\BrAut(A_{p,q})=\{\id\}$.

Put $c=(0_B,1)$. By \eqref{eq:A-dot} and~\eqref{eq:A-circle},
\begin{equation}\label{eq:embedded-C}
 (0_B,i)\cdot(0_B,j)=(0_B,i)\circ(0_B,j)=(0_B,i+j).
\end{equation}
Thus $c$ has order $q$ under both operations, and its $i$th power
under either operation is
\begin{equation}\label{eq:cyclic-powers}
 c^i=(0_B,i).
\end{equation}
Put $B_0=B\times\{0\}$. Then
\begin{equation}\label{eq:generation}
 (x,0)\cdot c^i=(x,0)\cdot(0_B,i)
 \overset{\eqref{eq:A-dot}}{=}(x,i).
\end{equation}

\begin{remark}\label{rem:aut-determined}
Let $f\in\BrAut(A_{p,q})$. By \eqref{eq:generation},
$f((x,i))=f((x,0))\cdot f(c)^i$.
Thus, if $f|_{B_0}=\id_{B_0}$ and $f(c)=c$, then $f=\id_{A_{p,q}}$.
\end{remark}

We prepare to verify the two conditions in Remark~\ref{rem:aut-determined}.
For $(x,0),(y,0)\in B_0$, direct calculation gives
\begin{equation}\label{eq:embedded-B-additive}
 (x,0)\cdot(y,0)\overset{\eqref{eq:A-dot}}{=}(x+y,0),
\end{equation}
\begin{equation}\label{eq:embedded-B-multiplicative}
 (x,0)\circ(y,0)\overset{\eqref{eq:A-circle}}{=}
 \left(\begin{pmatrix}
 x_1+y_1+x_3y_2\\ x_2+y_2\\ x_3+y_3
 \end{pmatrix},0\right)
 \overset{\eqref{eq:B-circle}}{=}(x\mathbin{\circ_B}y,0).
\end{equation}
By \eqref{eq:embedded-B-additive} and~\eqref{eq:embedded-B-multiplicative},
the map $(B,+,\circ_B)\to(B_0,\cdot,\circ),\ x\mapsto(x,0)$ is a skew
brace isomorphism, and by \eqref{eq:A-dot} and~\eqref{eq:A-circle},
the natural projection $\pi\colon A_{p,q}\to(C,+,+),\ (x,i)\mapsto i$
is a skew brace homomorphism.
We have $\ker\pi=B\times\{0\}=B_0$, so
$(B_0,\cdot)\trianglelefteq(A_{p,q},\cdot)$ and
$(B_0,\circ)\trianglelefteq(A_{p,q},\circ)$.
For each $\diamond\in\{\cdot,\circ\}$, $(B_0,\diamond)$ has order $p^3$ and index $q$ in $(A_{p,q},\diamond)$
with $p\nmid q$, so it is the unique Sylow $p$-subgroup and hence is
characteristic.

\begin{lemma}\label{lem:generator-actions}
For every $(x,0)\in B_0$, the following hold.
\begin{gather}
 c^i\cdot(x,0)\cdot c^{-i}=(\phi_i(x),0),
 \label{eq:c-dot-conjugation}\\
 \lambda_{c^i}^{A_{p,q}}((x,0))=(\gamma_i(x),0),
 \label{eq:c-lambda}\\
 c^i\circ(x,0)\circ c^{-i}=(\psi_i(x),0).
 \label{eq:c-circle-conjugation}
\end{gather}
\end{lemma}

\begin{proof}
\eqref{eq:c-dot-conjugation} follows from
\[
 \begin{split}
 c^i\cdot(x,0)\cdot c^{-i}
 &\overset{\eqref{eq:cyclic-powers}}{=}
 (0_B,i)\cdot(x,0)\cdot(0_B,-i)\\
 &\overset{\eqref{eq:transport-dot}}{=}
 (\phi_i(x),i)\cdot(0_B,-i)
 =(\phi_i(x),0).
 \end{split}
\]

To prove \eqref{eq:c-circle-conjugation}, we compute
\begin{equation}\label{eq:c-circle-product}
 \begin{split}
 c^i\circ(x,0)
 &=\bigl(D_i(0_B),i\bigr)\circ\bigl(D_0(x),0\bigr)\\
 &\overset{\eqref{eq:transport-circle}}{=}
 \bigl(D_i(\psi_0^{-1}(0_B)\circ_B x),i\bigr)
 =(D_i(x),i),
 \end{split}
\end{equation}
and
\[
 \begin{split}
 (\psi_i(x),0)\circ c^i
 &=\bigl(D_0(\psi_i(x)),0\bigr)\circ\bigl(D_i(0_B),i\bigr)\\
 &\overset{\eqref{eq:transport-circle}}{=}
 \bigl(D_i(\psi_i^{-1}(\psi_i(x))\circ_B 0_B),i\bigr)
 =(D_i(x),i).
 \end{split}
\]
Thus $c^i\circ(x,0)=(\psi_i(x),0)\circ c^i$, and hence
\eqref{eq:c-circle-conjugation} holds.

Finally, since $D_i=\phi_i\gamma_i$ and $\phi_{-i}=\phi_i^{-1}$,
\eqref{eq:c-lambda} follows from
\[
 \begin{split}
 \lambda_{c^i}^{A_{p,q}}((x,0))
 &\overset{\eqref{eq:lambda-definition}}{=}
 c^{-i}\cdot\bigl(c^i\circ(x,0)\bigr)
 \overset{\eqref{eq:c-circle-product}}{=}
 c^{-i}\cdot(D_i(x),i)\\
 &\overset{\eqref{eq:transport-dot}}{=}
 (\phi_{-i}D_i(x),0)
 =(\gamma_i(x),0).
 \end{split}
\]
\end{proof}

\begin{lemma}\label{lem:aut-normal-form}
For $f\in\BrAut(A_{p,q})$, there exist $\beta\in\BrAut(B)$, $w\in B$, and
$\ell\in C^\times=(\mathbb Z/q\mathbb Z)^\times$ such that
\begin{equation}\label{eq:aut-normal-form}
 f(c)=(w,\ell),\qquad f((x,0))=(\beta(x),0).
\end{equation}
\end{lemma}

\begin{proof}
Since $(B_0,\cdot)$ is characteristic in $(A_{p,q},\cdot)$,
we have $f(B_0)=B_0$. Under the identification $B\simeq B_0$,
the restriction of $f$ to $B_0$ gives $\beta\in\BrAut(B)$ with
$f((x,0))=(\beta(x),0)$.

Write $f(c)=(w,\ell)$ and recall the projection
$\pi\colon A_{p,q}\to C,\ (x,i)\mapsto i$.
Since $f((x,0))\in B_0=\ker\pi$, we have
\[
 \pi(f((x,i)))
 \overset{\eqref{eq:generation}}{=}
 \pi(f((x,0)))+i\,\pi(f(c))=i\ell.
\]
Since $\pi f\colon A_{p,q}\to C$ is surjective, there exists $(x,i)\in A_{p,q}$ such that
$1=(\pi f)((x,i))=i\ell$. Hence $\ell\in C^\times$.

\end{proof}

Let $f\in\BrAut(A_{p,q})$ be arbitrary, with $\beta,w,\ell$ as in
\eqref{eq:aut-normal-form}. We first show that $f(c)=c$, i.e., that
$w=0_B$ and $\ell=1$. We then show that $\beta=\id_B$ and conclude
from Remark~\ref{rem:aut-determined} that $\BrAut(A_{p,q})=\{\id\}$.

\begin{proposition}\label{prop:aut-restriction}
Let $f\in\BrAut(A_{p,q})$, with $\beta,w,\ell$ as in
\eqref{eq:aut-normal-form}. Then $\ell=1$, and there exist
$u\in\Fp^\times$ and $b\in\Fp$ such that
\begin{equation}\label{eq:beta-special}
 \beta=\begin{pmatrix}
  u^2&b&0\\
  0&u&0\\
  0&0&u
 \end{pmatrix}.
\end{equation}
\end{proposition}

\begin{proof}
By Lemma~\ref{lem:aut-normal-form}, $\beta\in\BrAut(B)$, so we may
write $\beta$ in the form given in \eqref{eq:AutB}.

By \eqref{eq:generation}, $(y,i)=(y,0)\cdot c^i$.
Since $(B_0,\cdot)$ is abelian, we have
\begin{equation}\label{eq:dot-conjugation}
 \begin{split}
 (y,i)\cdot(x,0)\cdot(y,i)^{-1}
 &=(y,0)\cdot\bigl(c^i\cdot(x,0)\cdot c^{-i}\bigr)\cdot(y,0)^{-1}\\
 &\overset{\eqref{eq:c-dot-conjugation}}{=}
 (y,0)\cdot(\phi_i(x),0)\cdot(y,0)^{-1}
 =(\phi_i(x),0).
 \end{split}
\end{equation}

We now apply $f$ to \eqref{eq:c-dot-conjugation} with $i=1$.
Since $\phi_1=\Phi$, we obtain
\[
 \begin{split}
 (\beta(\Phi(x)),0)
 &\overset{\eqref{eq:aut-normal-form}}{=}f((\Phi(x),0))\\
 &\overset{\eqref{eq:c-dot-conjugation}}{=}
 f(c)\cdot f((x,0))\cdot f(c)^{-1}\\
 &\overset{\eqref{eq:aut-normal-form}}{=}
 (w,\ell)\cdot(\beta(x),0)\cdot(w,\ell)^{-1}\\
 &\overset{\eqref{eq:dot-conjugation}}{=}
 (\phi_\ell(\beta(x)),0).
 \end{split}
\]
Thus $\beta\Phi=\phi_\ell\beta$. By \eqref{eq:generator-matrices} and~\eqref{eq:phi-powers},
\[
 \begin{pmatrix}
  uvr&br+t&t\\
  0&ur&0\\
  0&v&v
 \end{pmatrix}
 =
 \begin{pmatrix}
  r^\ell uv&r^\ell b&r^\ell t\\
  0&r^\ell u&0\\
  0&s_\ell u&v
 \end{pmatrix}.
\]
Comparing the $(2,2)$ entries gives $ur=r^\ell u$.
Since $u\ne0$ and $r$ has order $q$, we obtain $\ell=1$ in $C$.
With $s_1=1$, the $(1,3)$ and $(3,2)$ entries now give
$t=rt$ and $v=u$, respectively. Since $r\ne1$, we have $t=0$, and \eqref{eq:beta-special} follows.

\end{proof}

\begin{proposition}\label{prop:aut-fix-c}
For every $f\in\BrAut(A_{p,q})$, $f(c)=c$.
\end{proposition}

\begin{proof}
By Proposition~\ref{prop:aut-restriction} and \eqref{eq:beta-special},
$f(c)=(w,1)$ and $\beta(e_3)=ue_3$ with $u\ne0$.
Since $f$ preserves $\circ$, we have
\[
 \begin{array}{@{}r@{\;}c@{\;}l@{}}
 (w,1)\circ(ue_3,0)
 &\overset{\eqref{eq:aut-normal-form},\,\eqref{eq:beta-special}}{=}&
 f(c)\circ f((e_3,0))=f\bigl(c\circ(e_3,0)\bigr)\\
 &\overset{\eqref{eq:c-circle-conjugation}}{=}&
 f\bigl((\Psi(e_3),0)\circ c\bigr)\\
 &\overset{\eqref{eq:generator-matrices}}{=}&
 f\bigl((re_3,0)\circ c\bigr)=f((re_3,0))\circ f(c)\\
 &\overset{\eqref{eq:aut-normal-form},\,\eqref{eq:beta-special}}{=}&
 (rue_3,0)\circ(w,1).
 \end{array}
\]
By \eqref{eq:A-circle}, the two products are
\[
 (w,1)\circ(ue_3,0)
 =\left(\begin{pmatrix}w_1\\w_2\\w_3+ru\end{pmatrix},1\right)
\]
and
\[
 (rue_3,0)\circ(w,1)
 =\left(\begin{pmatrix}w_1+ruw_2\\w_2\\w_3+ru\end{pmatrix},1\right).
\]
Thus $w_1=w_1+ruw_2$, so $w_2=0$ since $ru\ne0$.

Applying $f$ to the equality $c\cdot c=c\circ c$ from
\eqref{eq:embedded-C} gives $f(c)\cdot f(c)=f(c)\circ f(c)$.
Since $w_2=0$, we have
\[
 f(c)\cdot f(c)
 \overset{\eqref{eq:A-dot}}{=}
 \left(\begin{pmatrix}(1+r)w_1\\0\\2w_3\end{pmatrix},2\right),
 \quad
 f(c)\circ f(c)
 \overset{\eqref{eq:A-circle}}{=}
 \left(\begin{pmatrix}(1+r^2)w_1\\0\\(1+r)w_3\end{pmatrix},2\right).
\]
Thus $f(c)\cdot f(c)=f(c)\circ f(c)$ gives $(r-r^2)w_1=0$ and
$(r-1)w_3=0$. Since $r\notin\{0,1\}$, we have $w_1=w_3=0$, so $w=0_B$.
Hence $f(c)=(0_B,1)=c$.
\end{proof}

\begin{fact}[{cf.~\cite[Lemma~2.3]{Tsang}}]\label{fact:lambda-automorphism}
For $f\in\Aut(A_{p,q},\cdot)$, we have
$f\in\BrAut(A_{p,q})$ if and only if
$f\lambda_a^{A_{p,q}}=\lambda_{f(a)}^{A_{p,q}}f$ for every $a\in A_{p,q}$.
\end{fact}

\begin{proposition}\label{prop:aut-fix-B}
For every $f\in\BrAut(A_{p,q})$, $f|_{B_0}=\id_{B_0}$.
\end{proposition}

\begin{proof}
Let $\beta$ be as in \eqref{eq:beta-special}. We first show that $b=0$.
Since $f(c)=c$ by Proposition~\ref{prop:aut-fix-c},
Fact~\ref{fact:lambda-automorphism} gives
$f\lambda_c^{A_{p,q}}=\lambda_c^{A_{p,q}}f$. Using \eqref{eq:c-lambda}
and~\eqref{eq:aut-normal-form}, we obtain
\[
 \begin{aligned}
 (f\lambda_c^{A_{p,q}})((x,0))
 &=f((\Gamma(x),0))=((\beta\Gamma)(x),0),\\
 (\lambda_c^{A_{p,q}}f)((x,0))
 &=\lambda_c^{A_{p,q}}((\beta(x),0))=((\Gamma\beta)(x),0).
 \end{aligned}
\]
Thus $\beta\Gamma=\Gamma\beta$. Using \eqref{eq:generator-matrices} and
\eqref{eq:beta-special},
\[
 \begin{aligned}
 \beta\Gamma
 &=\begin{pmatrix}u^2&b&0\\0&u&0\\0&0&u\end{pmatrix}
   \begin{pmatrix}r&0&0\\0&1&0\\0&-1&r\end{pmatrix}
 =\begin{pmatrix}ru^2&b&0\\0&u&0\\0&-u&ru\end{pmatrix},\\
 \Gamma\beta
 &=\begin{pmatrix}r&0&0\\0&1&0\\0&-1&r\end{pmatrix}
   \begin{pmatrix}u^2&b&0\\0&u&0\\0&0&u\end{pmatrix}
 =\begin{pmatrix}ru^2&rb&0\\0&u&0\\0&-u&ru\end{pmatrix}.
 \end{aligned}
\]
The $(1,2)$ entries give $b=rb$, so $b=0$ and
$\beta=\diag(u^2,u,u)$.

We next show that $u=1$. Since $f(c)=c$, we have
\[
 \begin{aligned}
 ((\beta\Psi)(x),0)
 &\overset{\eqref{eq:aut-normal-form}}{=}
 f((\Psi(x),0))
 \overset{\eqref{eq:c-circle-conjugation}}{=}
 f\bigl(c\circ(x,0)\circ\overline c\bigr)\\
 &\overset{\eqref{eq:aut-normal-form}}{=}
 c\circ(\beta(x),0)\circ\overline c
 \overset{\eqref{eq:c-circle-conjugation}}{=}
 ((\Psi\beta)(x),0).
 \end{aligned}
\]
Thus $\beta\Psi=\Psi\beta$.
The matrices are
\[
 \begin{aligned}
 \beta\Psi
 &=\begin{pmatrix}u^2&0&0\\0&u&0\\0&0&u\end{pmatrix}
   \begin{pmatrix}r^2&1&0\\0&r&0\\0&0&r\end{pmatrix}
 =\begin{pmatrix}r^2u^2&u^2&0\\0&ru&0\\0&0&ru\end{pmatrix},\\
 \Psi\beta
 &=\begin{pmatrix}r^2&1&0\\0&r&0\\0&0&r\end{pmatrix}
   \begin{pmatrix}u^2&0&0\\0&u&0\\0&0&u\end{pmatrix}
 =\begin{pmatrix}r^2u^2&u&0\\0&ru&0\\0&0&ru\end{pmatrix}.
 \end{aligned}
\]
The $(1,2)$ entries give $u^2=u$. Since $u\ne0$, $u=1$ and
$\beta=\id_B$.
\end{proof}

\begin{theorem}\label{thm:automorphisms}
$\BrAut(A_{p,q})=\{\id\}$.
\end{theorem}

\begin{proof}
This follows from Remark~\ref{rem:aut-determined} and
Propositions~\ref{prop:aut-fix-c} and~\ref{prop:aut-fix-B}.
\end{proof}

\begin{remark}\label{rem:specialization}
By Proposition~\ref{prop:choice-of-root}, all choices of $r\in\Fp^\times$
of order $q$ yield isomorphic skew braces.
We now take $q=2$ and fix $r=-1$ in \eqref{eq:generator-matrices}.

In the construction in~\cite[\S6]{Tsang}, take
$(\epsilon,\delta_1,\delta_2,\delta_3,\delta_4)=(-1,0,1,0,1)$.
Evaluating the formulas for $\phi_c,\gamma_c,\psi_c$ immediately
after (6.1) in that reference at $c=1$ gives our matrices
$\Phi,\Gamma,\Psi$, respectively.
Thus the construction in~\cite[\S6]{Tsang} yields $A_{p,2}$ for these parameters.

\end{remark}

For a group $G$ and a homomorphism $\theta\colon C\to\Aut(G)$, we write
$G\rtimes_\theta C$ for the semidirect product on $G\times C$.
For $g,h\in G$ and $i,j\in C$, its multiplication is given by
$(g,i)(h,j)=\bigl(g\,\theta(i)(h),\,i+j\bigr)$.

\begin{proposition}\label{prop:group-structures}
Identify $C_p$ with $(\Fp,+)$.
Define $\sigma\colon C\to\Aut(C_p^2)$ and $\tau\colon C\to\Aut(H_p)$
by $\sigma(i)\colon C_p^2\to C_p^2,\ (u,v)\mapsto(r^iu,r^iv)$ and
\[
 \tau(i)\colon H_p\longrightarrow H_p,\qquad
 \begin{pmatrix}1&a&d\\0&1&b\\0&0&1\end{pmatrix}
 \longmapsto
 \begin{pmatrix}
 1&r^ia&r^{2i}d+r^{i-1}s_i b\\
 0&1&r^ib\\
 0&0&1
 \end{pmatrix}.
\]
Then
\begin{align}
 (A_{p,q},\cdot)&\simeq C_p\times(C_p^2\rtimes_\sigma C),
 \label{eq:single-additive-group}\\
 (A_{p,q},\circ)&\simeq H_p\rtimes_\tau C.
 \label{eq:single-multiplicative-group}
\end{align}
\end{proposition}

\begin{proof}
By \eqref{eq:c-dot-conjugation} and \eqref{eq:c-circle-conjugation}, we obtain
$(A_{p,q},\cdot)\simeq(B,+)\rtimes_\phi C$ and
$(A_{p,q},\circ)\simeq\allowbreak(B,\circ_B)\rtimes_\psi C$,
where $\phi(i)=\phi_i$ and $\psi(i)=\psi_i$.

Since $r^{i+j}=r^ir^j$, the map
$\sigma\colon C\to\Aut(C_p^2)$ is a group homomorphism.
Define
\[
 \Theta\colon(A_{p,q},\cdot)\longrightarrow
 C_p\times(C_p^2\rtimes_\sigma C),\qquad (x,i)\longmapsto
 \left(x_3-\frac{x_2}{r-1},\bigl((x_1,x_2),i\bigr)\right).
\]
This map is bijective, with inverse
\[
 (z,((u,v),i))
 \longmapsto
 \left(\begin{pmatrix}u\\v\\z+v/(r-1)\end{pmatrix},i\right).
\]

We show that
$
 \Theta\bigl((x,i)\cdot(y,j)\bigr)
 =\Theta((x,i))\,\Theta((y,j))$.
Put $z:=x+\phi_i(y)
=(x_1+r^iy_1,\ x_2+r^iy_2,\ x_3+y_3+s_i y_2)^{\mathsf T}$.
Then $(x,i)\cdot(y,j)=(z,i+j)$ by \eqref{eq:transport-dot}.
The left-hand side is
\[
 \begin{aligned}
 &\Theta\bigl((x,i)\cdot(y,j)\bigr)=\Theta((z,i+j))\\
 &\quad\overset{\eqref{eq:A-dot}}{=}
 \left(
 x_3+y_3+s_i y_2-\frac{x_2+r^iy_2}{r-1},
 \bigl((x_1+r^iy_1,x_2+r^iy_2),i+j\bigr)
 \right)\\
 &\quad=
 \left(
 x_3+y_3-\frac{x_2+y_2}{r-1},
 \bigl((x_1+r^iy_1,x_2+r^iy_2),i+j\bigr)
 \right),
 \end{aligned}
\]
since $s_i=(r^i-1)/(r-1)$.
The right-hand side is
\[
 \begin{aligned}
 &\Theta((x,i))\,\Theta((y,j))\\
 &\quad=
 \left(
 x_3-\frac{x_2}{r-1}+y_3-\frac{y_2}{r-1},
 \bigl((x_1,x_2)+\sigma(i)(y_1,y_2),i+j\bigr)
 \right)\\
 &\quad=
 \left(
 x_3+y_3-\frac{x_2+y_2}{r-1},
 \bigl((x_1+r^iy_1,x_2+r^iy_2),i+j\bigr)
 \right).
 \end{aligned}
\]
Thus
$\Theta\colon (A_{p,q},\cdot)\to C_p\times(C_p^2\rtimes_\sigma C)$
is a group isomorphism.

For the multiplicative group, we use the isomorphism
$\iota$ in \eqref{eq:B-Heisenberg} to obtain
\[
 \iota(\psi_i(x))
 \overset{\eqref{eq:psi-powers}}{=}
 \iota\!\left(
 \begin{pmatrix}
  r^{2i}x_1+r^{i-1}s_i x_2\\
  r^ix_2\\
  r^ix_3
 \end{pmatrix}
 \right)
 \overset{\eqref{eq:B-Heisenberg}}{=}
 \begin{pmatrix}
  1&r^ix_3&r^{2i}x_1+r^{i-1}s_i x_2\\
  0&1&r^ix_2\\
  0&0&1
 \end{pmatrix}.
\]
By the definition of $\tau(i)$,
\[
 \tau(i)(\iota(x))
 \overset{\eqref{eq:B-Heisenberg}}{=}
 \tau(i)\!\left(
 \begin{pmatrix}
 1&x_3&x_1\\
 0&1&x_2\\
 0&0&1
 \end{pmatrix}
 \right)
 =
 \begin{pmatrix}
 1&r^ix_3&r^{2i}x_1+r^{i-1}s_i x_2\\
 0&1&r^ix_2\\
 0&0&1
 \end{pmatrix}.
\]
Thus $\iota\psi_i=\tau(i)\iota$, and hence
$\tau(i)=\iota\psi_i\iota^{-1}$. Since $\iota\colon (B,\circ_B)\to H_p$ is a group isomorphism and
$\psi_i\in\Aut(B,\circ_B)$, we have $\tau(i)\in\Aut(H_p)$.
Moreover, $\tau(0)=\id_{H_p}$ and
\[
 \tau(i+j)
=\iota\psi_{i+j}\iota^{-1}
 =\iota\psi_i\psi_j\iota^{-1}
 =(\iota\psi_i\iota^{-1})(\iota\psi_j\iota^{-1})
 =\tau(i)\tau(j).
\]
Hence $\tau\colon C\to\Aut(H_p)$ is a group homomorphism.
Since the group isomorphism $\iota\colon (B,\circ_B)\to H_p$ satisfies
$\tau(i)=\iota\psi_i\iota^{-1}$, we obtain
$
 (A_{p,q},\circ)
 \simeq(B,\circ_B)\rtimes_\psi C
 \simeq H_p\rtimes_\tau C$.
\end{proof}

\section{Proof of Theorem~\ref{thm:main}~\texorpdfstring{\eqref{item:main-product}}{(\ref{item:main-product})}}\label{sec:apq-products}

To prove \eqref{item:main-product}, we first prepare to apply
\eqref{item:main-direct-product-criterion} to direct products of the skew
braces $A_{p,q}$. For a group $G$ and $S\subseteq G$, write $C_G(S)$ for the centralizer of $S$ in $G$. A nontrivial skew brace $A$ is \emph{indecomposable} if
$A\simeq H\times K$ implies $|H|=1$ or $|K|=1$.

\begin{lemma}\label{lem:family-indecomposable}
 $A_{p,q}$ is indecomposable.
\end{lemma}

\begin{proof}
We have
\[
 \phi_i(e_1)
 \overset{\eqref{eq:phi-powers}}{=}
 \begin{pmatrix}r^i&0&0\\0&r^i&0\\0&s_i&1\end{pmatrix}
 \begin{pmatrix}1\\0\\0\end{pmatrix}
 =r^i e_1.
\]
Since $r$ has order $q$, we obtain
\[
 (x,i)\in C_{(A_{p,q},\cdot)}(B_0)
 \overset{\eqref{eq:dot-conjugation}}{\Longleftrightarrow} \phi_i=\id_B
 \Longleftrightarrow i=0.
\]
Therefore
\begin{equation}\label{eq:family-additive-centralizer}
 C_{(A_{p,q},\cdot)}(B_0)=B_0.
\end{equation}

Suppose $A_{p,q}=H\times K$.
Since $(B_0,\cdot)$ is the unique Sylow $p$-subgroup of $(A_{p,q},\cdot)$,
taking Sylow $p$-subgroups in $(A_{p,q},\cdot)=(H,\cdot)\times(K,\cdot)$
gives $(B_0,\cdot)=(B_0\cap H,\cdot)\times(B_0\cap K,\cdot)$.
By
\eqref{eq:direct-product-operations},
\[
 (B_0,\cdot,\circ)
 \simeq (B_0\cap H,\cdot,\circ)\times(B_0\cap K,\cdot,\circ).
\]
 Since $(B_0,\circ)\simeq H_p$ by \eqref{eq:B-Heisenberg}
and~\eqref{eq:embedded-B-multiplicative} and $H_p$ is nonabelian of
order $p^3$, either $B_0\cap H$ or $B_0\cap K$ is trivial.

Interchanging $H$ and $K$ if necessary, we may assume that
$B_0\cap K=\{1_{A_{p,q}}\}$. Then $B_0=B_0\cap H\subseteq H$.
Since $(H,\cdot)$ and $(K,\cdot)$ centralize each other
in $(A_{p,q},\cdot)$, we have
\[
 K\leq C_{(A_{p,q},\cdot)}(H)
  \leq C_{(A_{p,q},\cdot)}(B_0)
  \overset{\eqref{eq:family-additive-centralizer}}{=} B_0.
\]
Hence $K=B_0\cap K=\{1_{A_{p,q}}\}$.
\end{proof}

\begin{lemma}\label{lem:family-annihilator}
$\Ann(A_{p,q})=\{1_{A_{p,q}}\}$.
\end{lemma}

\begin{proof}
Identify $(B,+,\circ_B)$ with $(B_0,\cdot,\circ)$ by
\eqref{eq:embedded-B-additive} and~\eqref{eq:embedded-B-multiplicative}.
By \eqref{eq:family-additive-centralizer},
\[
 Z(A_{p,q},\cdot)\leq B_0.
\]
Since $(B_0,\cdot)\simeq C_p^3$ is abelian and
$B_0\cup\{c\}$ generates $(A_{p,q},\cdot)$ by \eqref{eq:generation},
\[
 Z(A_{p,q},\cdot)
 \overset{\eqref{eq:c-dot-conjugation}}{=}
 \{(x,0)\in B_0\mid\Phi(x)=x\}
 \overset{\eqref{eq:phi-powers}}{=}(\Fp e_3)\times\{0\}.
\]
We similarly obtain
\[
 \begin{split}
 Z(B_0,\circ)
 &\overset{\eqref{eq:embedded-B-multiplicative}}{=}
 \{(x,0)\in B_0\mid x\circ_B y=y\circ_B x\ \ (\forall y\in B)\}\\
 &\overset{\eqref{eq:B-circle}}{=}
 \{(x,0)\in B_0\mid x_3y_2=y_3x_2\ \ (\forall y\in B)\}= (\Fp e_1)\times\{0\}.
 \end{split}
\]
Thus
\[
 \begin{split}
 \Ann(A_{p,q})
 &\overset{\eqref{eq:annihilator}}{\subseteq}
 Z(A_{p,q},\cdot)\cap Z(A_{p,q},\circ)\\
 &\overset{\eqref{eq:family-additive-centralizer}}{=}
 \bigl(Z(A_{p,q},\cdot)\cap B_0\bigr)\cap Z(A_{p,q},\circ)\\
 &\subseteq Z(A_{p,q},\cdot)\cap Z(B_0,\circ)\\
 &= (\Fp e_3\cap\Fp e_1)\times\{0\}
 =\{1_{A_{p,q}}\}.
 \end{split}
\]
\end{proof}

For $\mu=1,\ldots,n$, let $p_\mu$ be an odd prime and $q_\mu>1$ a
divisor of $p_\mu-1$. Fix $r_\mu\in\mathbb F_{p_\mu}^{\times}$ of order $q_\mu$.
Put $C(\mu):=\mathbb Z/q_\mu\mathbb Z$ and
$B_0(\mu):=\mathbb F_{p_\mu}^3\times\{0\}$.
Write
$A_{p_\mu,q_\mu}=(\mathbb F_{p_\mu}^3\times C(\mu),\cdot_\mu,\circ_\mu)$
for the skew brace constructed as in \eqref{item:main-construction}
with $r=r_\mu$.
For the rest of this section, put $A:=\prod_{\mu=1}^n A_{p_\mu,q_\mu}$, so that
$|A|=\prod_{\mu=1}^nq_\mu p_\mu^3$.

\begin{corollary}\label{cor:apq-product-trivial}
$\BrAut(A)=\{\id\}$ if and only if
the pairs $(p_\mu,q_\mu)$ are pairwise distinct.
\end{corollary}

\begin{proof}
Put $A_\mu:=A_{p_\mu,q_\mu}$ for $\mu=1,\ldots,n$.
Condition \textup{(i)} of \eqref{item:main-direct-product-criterion}
holds by Theorem~\ref{thm:automorphisms}, and \textup{(iii)} holds since
$\Ann(A_\nu)=\{1_{A_\nu}\}$ by Lemma~\ref{lem:family-annihilator}.

Fix $\mu\ne\nu$. Since $A_\mu$ and $A_\nu$ are indecomposable by
Lemma~\ref{lem:family-indecomposable}, they have a common nontrivial
direct factor if and only if $A_\mu\simeq A_\nu$.
The order $|A_\mu|=q_\mu p_\mu^3$ determines $(p_\mu,q_\mu)$,
since $p_\mu$ is its largest prime divisor.
By Proposition~\ref{prop:choice-of-root}, the pair $(p_\mu,q_\mu)$
determines the isomorphism class of $A_\mu$ independently of the choice
of $r_\mu$. Hence $A_\mu\simeq A_\nu$ if and only if
$(p_\mu,q_\mu)=(p_\nu,q_\nu)$.

Thus conditions \textup{(i)}--\textup{(iii)} hold for
$\prod_{\mu=1}^n A_\mu$ if and only if
$(p_\mu,q_\mu)\ne(p_\nu,q_\nu)$ for every $\mu\ne\nu$.
The assertion follows from \eqref{item:main-direct-product-criterion}.
\end{proof}

\begin{proposition}\label{prop:product-isomorphism-factors}
Let $B_1,\ldots,B_m$ and $D_1,\ldots,D_n$ be indecomposable skew braces,
and suppose that $\Ann(D_\nu)=\{1_{D_\nu}\}$ for every $\nu$.
Then each skew brace isomorphism
$F\colon\prod_{\mu=1}^m B_\mu\to\prod_{\nu=1}^n D_\nu$
determines a unique bijection
$\rho_F\colon\{1,\ldots,m\}\to\{1,\ldots,n\}$ such that
$F(B_\mu)=D_{\rho_F(\mu)}$ for every $\mu$.
\end{proposition}

\begin{proof}
Since $F$ is an isomorphism,
$\prod_{\mu=1}^m F(B_\mu)=\prod_{\nu=1}^n D_\nu$. Put
$J_{\mu\nu}=F(B_\mu)\cap D_\nu$.
Since $\Ann(D_\nu)=\{1_{D_\nu}\}$ for every $\nu$, applying
\eqref{eq:intersection-decompositions} to these two decompositions gives
\[
 F(B_\mu)=\prod_{\nu=1}^n J_{\mu\nu},\qquad
 D_\nu=\prod_{\mu=1}^m J_{\mu\nu}.
\]
Since $F(B_\mu)\simeq B_\mu$ is indecomposable for each $\mu$,
there is a unique index $\rho_F(\mu)$ such that
$F(B_\mu)=J_{\mu,\rho_F(\mu)}$.
Since $D_\nu$ is indecomposable for each $\nu$,
there is a unique index $\mu'$ such that $D_\nu=J_{\mu'\nu}$.
By uniqueness in both decompositions, $\rho_F$ is a bijection, and we have
$F(B_\mu)=J_{\mu,\rho_F(\mu)}=D_{\rho_F(\mu)}$ for every $\mu$.
\end{proof}

For each $\mu$, let
$\sigma_\mu$ and $\tau_\mu$ denote the actions in
Proposition~\ref{prop:group-structures} for $(p_\mu,q_\mu,r_\mu)$.
Taking direct products in \eqref{eq:single-additive-group}
and~\eqref{eq:single-multiplicative-group}, we obtain
\begin{align}
 (A,\cdot)
 &\simeq\prod_{\mu=1}^n
 \bigl(C_{p_\mu}\times(C_{p_\mu}^2\rtimes_{\sigma_\mu}C(\mu))\bigr),
 \label{eq:product-additive-group}\\
 (A,\circ)
 &\simeq\prod_{\mu=1}^n
 \bigl(H_{p_\mu}\rtimes_{\tau_\mu}C(\mu)\bigr).
 \label{eq:product-multiplicative-group}
\end{align}

For a skew brace $D=(D,\cdot,\circ)$, put
$D^{\mathrm{op}}=(D,\cdot^{\mathrm{op}},\circ)$, where
$u\cdot^{\mathrm{op}}v=v\cdot u$ for $u,v\in D$.
Then $D^{\mathrm{op}}$ is a skew brace
by~\cite[Proposition~3.1]{KochTruman}.
By definition, $\BrAut(D^{\mathrm{op}})=\BrAut(D)$ and
$\Ann(D^{\mathrm{op}})=\Ann(D)$.
Moreover, since $(D^{\mathrm{op}})^{\mathrm{op}}=D$ and
$(X\times Y)^{\mathrm{op}}=X^{\mathrm{op}}\times Y^{\mathrm{op}}$,
$D$ is indecomposable if and only if $D^{\mathrm{op}}$ is indecomposable.

\begin{proposition}\label{prop:apq-opposite}
For every $\mu$, we have $A_{p_\mu,q_\mu}\not\simeq A_{p_\mu,q_\mu}^{\mathrm{op}}$.
\end{proposition}

\begin{proof}
Suppose that $F\colon A_{p_\mu,q_\mu}\to A_{p_\mu,q_\mu}^{\mathrm{op}}$ is a skew brace
isomorphism. The two skew braces have the same multiplicative group, so
$F\in\Aut(A_{p_\mu,q_\mu},\circ_\mu)$. Since $(B_0(\mu),\circ_\mu)$ is characteristic in $(A_{p_\mu,q_\mu},\circ_\mu)$,
\[
 F(Z(B_0(\mu),\circ_\mu))=Z(B_0(\mu),\circ_\mu).
\]

Here $e_1,e_2,e_3$ denote the standard basis of
$\mathbb F_{p_\mu}^3$.
As shown in the proof of Lemma~\ref{lem:family-annihilator},
$Z(B_0(\mu),\circ_\mu)=(\mathbb{F}_{p_\mu} e_1)\times\{0\}$ and
$Z(A_{p_\mu,q_\mu},\cdot_\mu)=(\mathbb{F}_{p_\mu} e_3)\times\{0\}$.
For $z=(te_1,0)\in Z(B_0(\mu),\circ_\mu)$ and $a=(x,i)\in A_{p_\mu,q_\mu}$, we have
$z\cdot_\mu a=(te_1+x,i)=z\circ_\mu a$
by \eqref{eq:A-dot} and~\eqref{eq:A-circle}.
Since $F(z)\in Z(B_0(\mu),\circ_\mu)$, we have
\[
 F(z)\cdot_\mu F(a)=F(z)\circ_\mu F(a)
 =F(z\circ_\mu a)=F(z\cdot_\mu a)=F(a)\cdot_\mu F(z).
\]
Thus $F(z)$ commutes with $F(a)$ in $(A_{p_\mu,q_\mu},\cdot_\mu)$ for every
$a\in A_{p_\mu,q_\mu}$. Since $F$ is surjective, $F(z)\in Z(A_{p_\mu,q_\mu},\cdot_\mu)$.
Hence $Z(B_0(\mu),\circ_\mu)=F(Z(B_0(\mu),\circ_\mu))\subseteq Z(A_{p_\mu,q_\mu},\cdot_\mu)$,
which would give $(\mathbb{F}_{p_\mu} e_1)\times\{0\}\subseteq(\mathbb{F}_{p_\mu} e_3)\times\{0\}$,
a contradiction.
\end{proof}

From now on, assume that the pairs $(p_\mu,q_\mu)$ are pairwise distinct.
For each $I\subseteq\{1,\ldots,n\}$, put
\[
 A_\mu(I)=
 \begin{cases}
  A_{p_\mu,q_\mu}^{\mathrm{op}} & \mu\in I,\\
  A_{p_\mu,q_\mu}               & \mu\notin I,
 \end{cases}
 \qquad
 A_I=\prod_{\mu=1}^n A_\mu(I).
\]
Write $\cdot_I$ and $\circ_I$ for the additive and multiplicative operations
of $A_I$, respectively.

\begin{proposition}\label{prop:opposite-products}
The following hold.
\begin{enumerate}[label=\textup{(OP\arabic*)},ref=OP\arabic*]
 \item\label{item:op-groups}
 For every $I$, we have
 \[
  (A_I,\cdot_I)\simeq(A,\cdot),\qquad (A_I,\circ_I)=(A,\circ),
 \]
 and $\BrAut(A_I)=\{\id\}$.

 \item\label{item:op-isomorphism}
 For all $I,J\subseteq\{1,\ldots,n\}$, we have $A_I\simeq A_J$ if and
 only if $I=J$.
\end{enumerate}
\end{proposition}

\begin{proof}
Let $I,J\subseteq\{1,\ldots,n\}$ and let $F\colon A_I\to A_J$ be a skew brace
isomorphism.
For every $\mu$, $A_\mu(I)$ and $A_\mu(J)$ are indecomposable by
Lemma~\ref{lem:family-indecomposable}, and
\[
 \Ann(A_\mu(I))=\Ann(A_\mu(J))=\{1_{A_{p_\mu,q_\mu}}\}
\]
by Lemma~\ref{lem:family-annihilator}.
Thus, by Proposition~\ref{prop:product-isomorphism-factors},
there exists $\rho\in S_n$ such that $F(A_\mu(I))=A_{\rho(\mu)}(J)$ for every $\mu$.
In particular,
\[
 q_\mu p_\mu^3=|A_\mu(I)|=|A_{\rho(\mu)}(J)|
 =q_{\rho(\mu)}p_{\rho(\mu)}^3,
\]
and hence
$(p_\mu,q_\mu)=(p_{\rho(\mu)},q_{\rho(\mu)})$.
Since the pairs are pairwise distinct, $\rho(\mu)=\mu$ for every $\mu$, so
\begin{equation}\label{eq:op-factor-image}
 F(A_\mu(I))=A_\mu(J).
\end{equation}

\emph{Proof of \eqref{item:op-groups}.}
By the definition of the opposite skew brace, we have
$(A_I,\circ_I)=(A,\circ)$.
For $a_\mu\in A_{p_\mu,q_\mu}$, define $b_\mu\in A_{p_\mu,q_\mu}$ and $f_I$ by
\[
 f_I\colon(A_I,\cdot_I)\longrightarrow(A,\cdot),\quad
 (a_\mu)_{\mu=1}^n\longmapsto(b_\mu)_{\mu=1}^n,\quad
 b_\mu=
 \begin{cases}
  a_\mu^{-1} & \mu\in I,\\
  a_\mu      & \mu\notin I.
 \end{cases}
\]
For $\mu\in I$ and $u,v\in A_{p_\mu,q_\mu}$, we have
$(u\cdot_\mu^{\mathrm{op}}v)^{-1}
=(v\cdot_\mu u)^{-1}=u^{-1}\cdot_\mu v^{-1}$.
Hence $f_I$ is a group isomorphism.

It remains to show that $\BrAut(A_I)=\{\id\}$.
Let $F\in\BrAut(A_I)$. Taking $J=I$ in \eqref{eq:op-factor-image}, we obtain
$F(A_\mu(I))=A_\mu(I)$ for every $\mu$.
Since $\BrAut(A_{p_\mu,q_\mu})=\BrAut(A_{p_\mu,q_\mu}^{\mathrm{op}})$,
Theorem~\ref{thm:automorphisms} gives
\[
 F|_{A_\mu(I)}\in\BrAut(A_\mu(I))=\{\id\}
\]
for every $\mu$.
Hence $F=\id_{A_I}$.

\emph{Proof of \eqref{item:op-isomorphism}.}
Suppose that $A_I\simeq A_J$. By \eqref{eq:op-factor-image}, any
isomorphism $A_I\to A_J$ restricts to an isomorphism
$A_\mu(I)\to A_\mu(J)$ for every $\mu$.
Since $A_{p_\mu,q_\mu}\not\simeq A_{p_\mu,q_\mu}^{\mathrm{op}}$ by
Proposition~\ref{prop:apq-opposite}, it follows that
$\mu\in I\iff\mu\in J$ for every $\mu$. Thus $I=J$.
Conversely, if $I=J$, then $A_I=A_J$.
\end{proof}

For distinct $I,J\subseteq\{1,\ldots,n\}$, by \eqref{item:op-groups} and \eqref{item:op-isomorphism}, we have
$
 A_I\not\simeq A_J$, and  $\BrAut(A_I)=\BrAut(A_J)=\{\id\}$.
As $I$ ranges over the subsets of $\{1,\ldots,n\}$, the construction yields
$2^n$ pairwise nonisomorphic skew braces $A_I$, each with trivial automorphism group. Their additive and multiplicative
groups are isomorphic to the groups in \eqref{eq:product-additive-group}
and \eqref{eq:product-multiplicative-group}, respectively.

\begin{example}\label{ex:opposite-products}
Take $n=3$ and $(p_1,q_1)=(7,3)$, $(p_2,q_2)=(13,3)$,
and $(p_3,q_3)=(19,3)$.
For $I=\{1,2\}$ and $J=\{1\}$, we have
\[
 \begin{aligned}
 A_I&=A_{7,3}^{\mathrm{op}}\times A_{13,3}^{\mathrm{op}}\times A_{19,3},\\
 A_J&=A_{7,3}^{\mathrm{op}}\times A_{13,3}\times A_{19,3}.
 \end{aligned}
\]
Then $A_I\not\simeq A_J$ and $\BrAut(A_I)=\BrAut(A_J)=\{\id\}$.
Taking all subsets of $\{1,2,3\}$ gives $2^3=8$ pairwise
nonisomorphic skew braces, each with trivial automorphism group.
\end{example}

\section*{Acknowledgments}
This work was supported by JST SPRING, Grant Number JPMJSP2152.
I thank Professor Koichi Betsumiya for his guidance and encouragement
throughout this research.
I also thank Yuta Kozakai and Cindy (Sin Yi) Tsang
for helpful discussions and valuable comments.

\end{document}